\documentclass[11pt,reqno]{amsart}
\usepackage[T1]{fontenc}
\usepackage{lmodern,amssymb,microtype}
\usepackage[textwidth=6.2in,textheight=9in,centering]{geometry}
\usepackage[colorlinks=true,allcolors=blue]{hyperref}
\newtheorem*{maintheorem}{Main Theorem}
\newtheorem{lemma}{Lemma}[section]
\newtheorem{theorem}[lemma]{Theorem}
\newtheorem*{corollary}{Corollary}
\newtheorem{proposition}[lemma]{Proposition}
\newtheorem{fact}{Fact}
\newtheoremstyle{claimstyle}{\baselineskip}{\smallskipamount}
  {\itshape}{}{\bfseries}{.}{.5em}{}
\theoremstyle{claimstyle}
\newtheorem{claim}{Claim}
\newcommand{\numberclaimswithin}[1]{%
  \setcounter{claim}{0}%
  \renewcommand{\theclaim}{\csname the#1\endcsname.\arabic{claim}}%
  \renewcommand{\theHclaim}{#1.\csname theH#1\endcsname.\arabic{claim}}%
}
\theoremstyle{definition}
\newtheorem{definition}[lemma]{Definition}
\newtheorem{question}[lemma]{Question}
\newtheorem*{quotedquestion}{Question}
\newenvironment{claimproof}[1]{%
  \renewcommand{\qedsymbol}{{\tiny \tref{Claim}{#1}} \(\square\)}%
  \begin{proof}[Proof of \tref{Claim}{#1}]%
}{%
  \end{proof}%
}

\newcommand{\N}{\mathbb N}
\newcommand{\cb}{\chi_{\mathrm B}}

\DeclareMathOperator{\ran}{ran}
\newcommand{\G}{\mathcal G}
\newcommand{\HH}{\mathcal H}
\newcommand{\Sh}{\mathcal G_{\mathcal S}}
\newcommand{\tref}[2]{\hyperref[#2]{#1~\ref*{#2}}}
\title[A four-color counterexample to Hedetniemi's conjecture for Borel graphs]{A four-color counterexample to Hedetniemi's conjecture for Borel graphs}
\hypersetup{bookmarksdepth=3,pdftitle={A four-color counterexample to Hedetniemi\textquoteright{}s conjecture for Borel graphs},
  pdfauthor={Jialiang He}}
\author{Jialiang He}
\address{College of Mathematics, Sichuan University, Chengdu, China}
\email{\href{mailto:jialianghe@scu.edu.cn}{jialianghe@scu.edu.cn}}
\thanks{The author was supported by the National Natural Science Foundation
of China (Grant No.~12671002).}
\date{}
\begin{document}
\begin{abstract}
Hedetniemi conjectured that the chromatic number of the categorical product of two
finite graphs equals the smaller of the chromatic numbers of its
factors. The conjecture holds when both finite graphs are four-chromatic.
For two five-chromatic finite graphs, however, the categorical
product can be four-chromatic. For a Borel graph, the Borel chromatic
number is the least number of colors needed for a Borel coloring.
Kechris and Marks proved the corresponding equality when the smaller Borel chromatic
number is at most three. We construct two Borel graphs,
each of Borel chromatic number four, whose categorical product
has Borel chromatic number three. Thus four is the least possible
value of the smaller Borel chromatic number for which the equality
can fail. We can fix the second factor and,
for each cardinal $4\le m\le\aleph_0$, choose a locally finite
bipartite Borel graph of Borel chromatic number $m$ as the first
factor. In every case the categorical product has Borel chromatic
number three.
\end{abstract}
\maketitle

\section{Introduction}

A graph $\G=(X,E)$ consists of a vertex set $X$ and a symmetric,
irreflexive edge relation $E\subseteq X^2$. We write $x\sim_{\G}x'$
when $(x,x')\in E$. A $k$-coloring of $\G$ is a map $c\colon X\to k$
such that $c(x)\ne c(x')$ whenever $x\sim_{\G}x'$.
The chromatic number $\chi(\G)$ is the least cardinal $k$ for which
$\G$ admits a $k$-coloring.

If $\HH$ is a graph on $Y$, the categorical product $\G\times\HH$ is the graph on
$X\times Y$ given by
\[
  (x,y)\sim_{\G\times\HH}(x',y')
  \quad\Longleftrightarrow\quad
  x\sim_{\G}x' \ \text{and}\ y\sim_{\HH}y'.
\]

Hedetniemi \cite[Conjecture~1.2]{Hedetniemi} conjectured that for
all finite graphs $\G$ and $\HH$,
\[
 \chi(\G\times\HH)=\min\{\chi(\G),\chi(\HH)\},
\]
and proved this equality whenever $\min\{\chi(\G),\chi(\HH)\}\leq 3$
\cite[Corollary~1.26b and Proposition~1.27]{Hedetniemi}.
The case $\chi(\G)=4\le\chi(\HH)$ is due to El-Zahar and Sauer
\cite{ES} (see also \cite[Theorem~2]{Zhu}).
Shitov \cite{Shitov} constructed finite graphs with
$\chi(\G\times\HH)<\min\{\chi(\G),\chi(\HH)\}$.
Tardif \cite{Tardif} obtained such a pair with
$\chi(\G)=\chi(\HH)=5$ and $\chi(\G\times\HH)=4$.

For arbitrary graphs, Hajnal \cite[Theorem~2]{Hajnal} proved that
\[
  \chi(\HH)<\aleph_0\leq\chi(\G)
  \quad\Longrightarrow\quad
  \chi(\G\times\HH)=\chi(\HH).
\]
He also constructed graphs with $\chi(\G)=\chi(\HH)=\kappa$ and
$\chi(\G\times\HH)=\aleph_0$ for $\kappa=\aleph_1$
\cite[Theorem~1]{Hajnal}. In the constructible universe, Rinot
\cite[Theorem~B]{Rinot} obtained such graphs for every uncountable
successor cardinal $\kappa$.

A graph $\G=(X,E)$ is Borel if $X$ is a standard Borel space and $E$
is Borel in $X^2$. The Borel chromatic number $\cb(\G)$ is the least
cardinality of a Polish space $C$ for which $\G$ admits a Borel
coloring $c\colon X\to C$.
Let $\G$ and $\HH$ be Borel graphs. Since the coordinate projections give
$\cb(\G\times\HH)\le\min\{\cb(\G),\cb(\HH)\}$, the equality
\[
  \cb(\G\times\HH)=\min\{\cb(\G),\cb(\HH)\}
\]
is equivalent to the assertion that for every cardinal $k$,
\[
  \cb(\G)\ge k \ \text{and}\ \cb(\HH)\ge k
  \quad\Longrightarrow\quad \cb(\G\times\HH)\ge k.
\]
Kechris, Solecki, and Todor\v cevi\'c \cite[Corollary~6.11]{KST}
proved this implication for $k=2^{\aleph_0}$, and Kechris and Marks
\cite[Proposition~4.25]{KM} proved it for $k=3$. Carroy, Miller, Schrittesser,
and Vidny\'anszky \cite[Theorem~1.1]{CMSV} also obtained the case $k=3$
by showing that the class of Borel graphs of Borel chromatic number
at least three has a one-element basis $\{\mathbb L_0\}$ under Borel
homomorphisms.

The case $k=4$, which El-Zahar and Sauer settled for finite graphs,
remained open for Borel graphs until the present work.
Kechris and Marks \cite[questions following Proposition~4.25]{KM}
asked whether $\cb(\G\times\HH)\ge4$ whenever both factors have Borel
chromatic number at least four. They also asked whether, as in
Hajnal's theorem for ordinary chromatic numbers,
\[
  \cb(\HH)<\aleph_0\leq\cb(\G)
  \quad\Longrightarrow\quad
  \cb(\G\times\HH)=\cb(\HH).
\]
Carroy, Miller, Schrittesser, and Vidny\'anszky \cite[Problem~6.2]{CMSV}
asked whether
$\cb(\G\times\HH)=\min\{\cb(\G),\cb(\HH)\}$ whenever
$\min\{\cb(\G),\cb(\HH)\}\le4$.

Todor\v cevi\'c and Vidny\'anszky \cite[Theorem~1.3]{TV} showed that
the set of closed $C\subseteq[\N]^\N$ for which the shift graph
restricted to $C$ admits a Borel three-coloring is
$\boldsymbol{\Sigma}^1_2$-complete. Consequently, the Borel graphs
of Borel chromatic number at least four have no countable basis
under Borel homomorphisms. In the same paper
\cite[Proposition~5.2]{TV}, they constructed lightface $\Delta^1_1$
graphs $\G$ and $\HH$ with $\cb(\G)=\aleph_0$ such that $\HH$
admits no lightface $\Delta^1_1$ $k$-coloring for any finite $k$,
yet their categorical product admits a lightface $\Delta^1_1$ three-coloring.
The graph $\HH$ in their example admits a Borel three-coloring.
Our first factor comes from a boldface version of their construction.
We construct a new second factor of Borel chromatic number at least four.
Following their suggestion \cite[discussion preceding Question~5.4]{TV},
we adapt their method to give a Borel three-coloring of the
categorical product.
Our main result is as follows.

\begin{maintheorem}\phantomsection\label{th:example}
There are Borel graphs $\G$ and $\HH$ such that
\[
 \cb(\G)=\aleph_0,\qquad \cb(\HH)\geq 4,\qquad \cb(\G\times\HH)=3.
\]
\end{maintheorem}

\begin{corollary}\phantomsection\label{cor:four}
There is a Borel graph $\HH_*$ such that for every cardinal
$4\le m\le\aleph_0$ there is a locally finite bipartite Borel graph
$\G_m$ satisfying
\[
  \bigl(\cb(\G_m),\cb(\HH_*),\cb(\G_m\times\HH_*)\bigr)=(m,4,3).
\]
\end{corollary}

Thus four is the least possible value of
$\min\{\cb(\G),\cb(\HH)\}$ for which the categorical product formula can fail.
The triple $(4,4,3)$ answers both four-color questions in the
negative, and $(\aleph_0,4,3)$ also refutes the proposed Borel
analogue of Hajnal's theorem.

We outline the ideas behind the construction. Our starting point is
a uniformization question of Todor\v cevi\'c and Vidny\'anszky
\cite[Question~5.7]{TV} about Borel families of shift graphs.
We construct a Borel family $(B_t)_{t\in\N^\N}$ of proper subsets of $[\N]^\N$.
Each $w\in[\N]^\N\setminus B_t$ determines a three-coloring of the
shift graph on $B_t$, with the color of $y\in B_t$ depending Borelly
on $(t,y,w)$.
Our first factor is the disjoint union of these
shift graphs, and it has no finite Borel coloring.

For the second factor we use the connection with uniformization in
the other direction.
Each vertex carries a sequence $(x_i,z_i)_{i\in\N}$ and a map
$c\colon\N^{<\N}\to3$. The $x_i$ are distinct, and $z_i\notin B_{x_i}$
for every $i$. The map $c$ determines a color for each
$t\in\N^\N\setminus\{x_i:i\in\N\}$.
Adjacent vertices enumerate the same set of pairs and assign
different colors to each such $t$.
A Borel three-coloring would give a Borel
choice of a real outside the set of first coordinates, depending only
on the set of pairs. A form of Friedman's diagonal argument
\cite[Proposition~C]{Friedman} rules out such a choice.

Consider a vertex of the categorical product. Its first coordinate is
$(t,y)$, and its second carries the sequence $(x_i,z_i)_{i\in\N}$ and
the map $c$. If $t=x_i$ for some $i$, we use the color of $y$ in the
three-coloring determined by $z_i$.
Otherwise, we use the color that $c$ determines at $t$.

Sections~\ref{sec:first-factor} and~\ref{sec:second-factor} construct
the two factors. Section~\ref{sec:example-proof} computes the Borel
chromatic number of their categorical product.

We use standard notation from descriptive set theory.
We write $\N=\{0,1,2,\ldots\}$ and give the Baire space $\N^\N$ its
usual product topology. We identify each infinite subset of $\N$ with
its increasing enumeration and give the space $[\N]^\N$ of all such
subsets the topology inherited from $\N^\N$. For $A\subseteq X\times Y$
and $x\in X$, write $A_x=\{y\in Y:(x,y)\in A\}$. For a graph $\G$
on $X$ and a set $D\subseteq X$, write $\G\upharpoonright D$ for the
subgraph induced by $D$.

\section{The first factor}\label{sec:first-factor}

We construct the first factor as an induced subgraph $\G\upharpoonright B$
of the disjoint union $\G=\bigsqcup_{t\in\N^\N}\Sh$. Here $\Sh$ is the
shift graph on $[\N]^\N$ joining each $y$ to
$\mathcal S(y)=y\setminus\{\min y\}$. Let $E_{\mathcal S}$ be its edge
relation. The graph $\G$ on $\N^\N\times[\N]^\N$ is given by
\[
 (t,y)\sim_{\G}(t',y')\quad\Longleftrightarrow\quad
 t=t' \ \text{and}\ y\,E_{\mathcal S}\,y'.
\]

We use two facts about eventual domination on $[\N]^\N$.
For $x,y\in[\N]^\N$, write $x\leq^*y$ if $x(n)\leq y(n)$ for all
sufficiently large $n$.

\begin{fact}[{\cite[proof of Lemma~4.6]{TV}}]\label{fact:pf-complexity}
For every closed set $C\subseteq(\N^\N)^2\times[\N]^\N$, the set
\[
 P_C=\{(r,t,y)\in(\N^\N)^2\times[\N]^\N:
          (\forall x\in C_{(r,t)})\ x\not\leq^*y\}
\]
is a $G_\delta$ set.
\end{fact}

\begin{fact}[{Di Prisco and Todor\v cevi\'c, see \cite[proof of Lemma~4.5]{TV}}]\label{fact:shift-coloring}
There is a Borel map $c\colon\{(y,w)\in([\N]^\N)^2:w\not\leq^*y\}\to3$
such that for every $w\in[\N]^\N$, the map $y\mapsto c(y,w)$ is a
Borel three-coloring of $\Sh\upharpoonright\{y:w\not\leq^*y\}$.
\end{fact}

\begin{proposition}\label{prop:tv}
There is a $G_\delta$ set $B\subseteq\N^\N\times[\N]^\N$ with the
following properties.
\begin{enumerate}
\item[(i)] Every section of $B^c$ is nonempty.
\item[(ii)] $\cb(\G\upharpoonright B)=\aleph_0$.
\item[(iii)] There is a Borel map
\[
 \beta\colon\{((t,y),w)\in B\times[\N]^\N:w\notin B_t\}\to3
\]
such that for every $t\in\N^\N$ and every $w\in[\N]^\N\setminus B_t$, the map
$y\mapsto\beta((t,y),w)$ is a Borel three-coloring of $\Sh\upharpoonright B_t$.
\end{enumerate}
\end{proposition}
\begin{proof}
\numberclaimswithin{lemma}
We adapt the proof of \cite[Proposition~5.2]{TV}.
Fix $A\subseteq\N^\N$ in $\boldsymbol{\Pi}^1_2\setminus
\boldsymbol{\Sigma}^1_2$ \cite[Theorem~37.7]{Kechris}.
Since $A^c$ is $\boldsymbol{\Sigma}^1_2$, it is the projection of a
coanalytic set $P\subseteq(\N^\N)^2$. The complement $Q=(\N^\N)^2\setminus P$
is analytic, and
\[
 r\in A\quad\Longleftrightarrow\quad
 (\forall t\in\N^\N)\ (r,t)\in Q.
\]
Choose a closed set $C\subseteq(\N^\N)^2\times[\N]^\N$ whose projection
onto the first two coordinates is $Q$. Then
\[
 r\in A\quad\Longleftrightarrow\quad
 (\forall t\in\N^\N)\ C_{(r,t)}\ne\varnothing.
\]
Let $B'=P_C$, which is $G_\delta$ by \tref{Fact}{fact:pf-complexity}.
We will choose $r\in\N^\N$ so that the section
\[
 B'_r=\{(t,y)\in\N^\N\times[\N]^\N:
           (\forall x\in C_{(r,t)})\ x\not\leq^*y\}
\]
satisfies (i)--(iii).
Let
\[
 D=\{r\in\N^\N:\cb(\G\upharpoonright B'_r)<\aleph_0\}.
\]

\begin{claim}\label{clm:finite-coloring-parameters}
The set $D$ is $\boldsymbol{\Sigma}^1_2$.
\end{claim}
\begin{claimproof}{clm:finite-coloring-parameters}
By \cite[Fact~2.1]{TV}, the codes for Borel subsets of
$\N^\N\times[\N]^\N$ form a coanalytic subset of $\N^\N$, and we may
choose an analytic set $U$ and a coanalytic set $V$ in
$(\N^\N)^2\times[\N]^\N$ such that for each Borel code $a$ the sections
$U_a$ and $V_a$ both equal the set coded by $a$.

Fix an integer $k\ge1$. To code a Borel $k$-coloring of
$\G\upharpoonright B'_r$, we use $k$ codes for Borel sets
that cover $B'_r$ and whose intersections with $B'_r$ are $\G$-independent.
For $\vec a=(a_i)_{i<k}\in(\N^\N)^k$, define
\[
\begin{aligned}
 R_k(r,\vec a)\iff{}&
     \bigwedge_{i<k}(a_i\text{ is a Borel code})\\
 &{}\land(\forall u)\Bigl[(r,u)\in B'\ \Longrightarrow\
     \bigvee_{i<k}(u\in V_{a_i})\Bigr]\\
 &{}\land(\forall u,v)\Bigl[(r,u)\in B'\land(r,v)\in B'\land u\sim_{\G}v\\
 &\hphantom{{}\land(\forall u,v)}\quad\Longrightarrow\
     \bigwedge_{i<k}(u\notin U_{a_i}\lor v\notin U_{a_i})\Bigr].
\end{aligned}
\]
The defining formula shows that $R_k$ is coanalytic.

Now we show that
\[
 D=\bigcup_{k\ge1}\{r:(\exists\vec a\in(\N^\N)^k)\ R_k(r,\vec a)\}.
\]
If $r\in D$, fix a Borel $k$-coloring of $\G\upharpoonright B'_r$ for
some $k\ge1$. Since $B'_r$ is Borel, the color classes are Borel subsets
of $\N^\N\times[\N]^\N$. Their codes $\vec a$ satisfy $R_k(r,\vec a)$.
Conversely, if $R_k(r,\vec a)$ holds, then
$u\mapsto\min\{i<k:u\in V_{a_i}\}$ is a Borel $k$-coloring of
$\G\upharpoonright B'_r$, so $r\in D$. Thus $D$ is a countable union of
projections of coanalytic sets and hence is $\boldsymbol{\Sigma}^1_2$.\qedhere
\end{claimproof}

Since $A$ is not $\boldsymbol{\Sigma}^1_2$, \tref{Claim}{clm:finite-coloring-parameters}
gives $A\ne D$. Fix $r\in A\mathbin{\triangle}D$. If $r\in D\setminus A$,
then $C_{(r,t)}=\varnothing$ for some $t$, so $B'_{(r,t)}=[\N]^\N$.
This contradicts $r\in D$ since $\cb(\Sh)=\aleph_0$
\cite[Example~3.2]{KST}.
Thus $r\in A\setminus D$.

We now verify (i)--(iii) for the $G_\delta$ set $B=B'_r$.
\begin{enumerate}
\item[(i)] Fix $t\in\N^\N$. Since $r\in A$, the section $C_{(r,t)}$ is
nonempty. Every $x\in C_{(r,t)}$ lies outside $B_t$ since $x\leq^*x$.

\item[(ii)] Since $r\notin D$, $\G\upharpoonright B$ has no finite
Borel coloring. The map $(t,y)\mapsto\min y$ is a Borel coloring into
$\N$, so $\cb(\G\upharpoonright B)=\aleph_0$.

\item[(iii)] If $w\notin B_t$, choose $x\in C_{(r,t)}$ with $x\leq^*w$.
For every $y\in B_t$ we have $x\not\leq^*y$, hence $w\not\leq^*y$.
Let $c$ be the Borel map from \tref{Fact}{fact:shift-coloring} and set
$\beta((t,y),w)=c(y,w)$. Then $\beta$ is Borel, and for each $w\notin B_t$,
$y\mapsto\beta((t,y),w)$ is a three-coloring of $\Sh\upharpoonright B_t$.\qedhere
\end{enumerate}
\end{proof}

Our choice of $B$ also answers the following uniformization question.

\begin{quotedquestion}[{Todor\v cevi\'c and Vidny\'anszky \cite[Question~5.7]{TV}}]
Let $B\subset\N^\N\times[\N]^\N$ be a Borel set such that for all
$x\in\N^\N$ the graph $\Sh|_{B_x}$ has finite Borel chromatic number.
Does $B^c$ have a full Borel uniformization?
\end{quotedquestion}

For the set $B$ in \tref{Proposition}{prop:tv}, (i) and (iii) give a
Borel three-coloring of each $\Sh\upharpoonright B_t$. A full Borel uniformization $v$ of $B^c$ would satisfy
$v(t)\notin B_t$ for every $t$, so $(t,y)\mapsto\beta((t,y),v(t))$
would be a Borel three-coloring of $\G\upharpoonright B$, contrary to (ii).
Thus $B$ gives a negative answer to Question~5.7 of Todor\v cevi\'c and Vidny\'anszky.

\section{The second factor}\label{sec:second-factor}

Let $B$ be the set from \tref{Proposition}{prop:tv}. Its complement $B^c$
is a Borel relation with nonempty sections. We construct the second
factor for an arbitrary Borel relation $F\subseteq\N^\N\times[\N]^\N$
with nonempty sections and take $F=B^c$ in Section~\ref{sec:example-proof}.

For $f\colon\N\to F$, let $f_0,f_1$ be its coordinate maps and let
$(x_i,z_i)=f(i)$ for each $i\in\N$.
Let
\[
 Z=\{f\in F^\N:f_0\text{ is injective}\}.
\]
For $f\in Z$, we write
\[
 \ran(f)=\{(x_i,z_i):i\in\N\},\qquad \ran(f_0)=\{x_i:i\in\N\}.
\]

For $s\in\N^{<\N}$, let $[s]=\{x\in\N^\N:s\subseteq x\}$.
Two finite sequences $w,w'$ are \emph{compatible} if one extends the other,
equivalently, if $[w]\cap[w']\ne\varnothing$.
For $x\in\N^\N$, put
\[
 \mathcal A_x=\{(x\upharpoonright n)^\frown k:
                    n,k\in\N,\ k\ne x(n)\}.
\]
The sets $[w]$, $w\in\mathcal A_x$, partition $\N^\N\setminus\{x\}$.
In the following definition we take $x=f_0(0)$ and use $c(w)$ as the
color of every point of $[w]$ for $w\in\mathcal A_x$.

\begin{definition}\label{def:graph}
The vertex set of $\HH$ is
\[
 V(\HH)=\bigl\{(f,c)\in Z\times3^{\N^{<\N}}:
     c(w)=0 \text{ for every } w\notin\mathcal A_{f_0(0)}\bigr\}.
\]
A pair $((f,c),(f',c'))$ of vertices belongs to $E(\HH)$ if and only if
$\ran(f)=\ran(f')$ and $c(w)\ne c'(w')$ for every pair of compatible
sequences $w\in\mathcal A_{f_0(0)}$ and $w'\in\mathcal A_{f'_0(0)}$.
\end{definition}

It follows directly from the definition that $V(\HH)$ and $E(\HH)$ are Borel.

To explain the design of $\HH$, consider the second factor in
\cite[proof of Proposition~5.2]{TV}. It is the shift graph
\[
  \Sh\upharpoonright\{y\in[\N]^\N:(\forall w\in P)\ w\not\leq^*y\},
\]
where $P\subseteq[\N]^\N$ is a fixed nonempty closed set. Fix any
$w\in P$. Every vertex $y$ satisfies $w\not\leq^*y$, so
$y\mapsto c(y,w)$ from \tref{Fact}{fact:shift-coloring} gives a
Borel three-coloring of the entire second factor.

By Friedman's Borel diagonalization theorem
\cite[Proposition~C]{Friedman}, no Borel map can assign to each
sequence of reals a real outside its range and take the same value
on all enumerations of the same countable set. To rule out such a
choice of coloring parameters, we include in each vertex $(f,c)$ of
$\HH$ a sequence $f$ whose first coordinates enumerate the reals to
be avoided. Fix the set of pairs enumerated by a vertex, and choose $t$ outside
its set of first coordinates. Color each vertex $(f,c)$ enumerating
those pairs by $c(s)$, where $s$ is the unique initial segment of
$t$ in $\mathcal A_{f_0(0)}$. The initial segments used at adjacent
vertices are compatible, so their colors differ.
We chose the edge relation so that any Borel
three-coloring of $\HH$ would yield a Borel choice of such a $t$
depending only on $\ran(f)$. Since this choice may use the second
coordinates $z_i$, we need the following version of Friedman's theorem
for sequences of pairs.

\begin{lemma}\label{lem:friedman}
There is no Borel map $r\colon Z\to\N^\N$ such that
$r(f)\notin\ran(f_0)$ for every $f\in Z$ and
$r(f)=r(f')$ whenever $f,f'\in Z$ have the same range.
\end{lemma}
\begin{proof}
Suppose such an $r$ exists. By the axiom of choice, fix
$z_x\in F_x$ for each $x\in\N^\N$.
Put $D=\{(x,z_x):x\in\N^\N\}$ and give $D$ the discrete topology,
as in Friedman's category argument \cite[Appendix, proof of Proposition~C]{Friedman}.

Let $M$ be the space of injective sequences in $D^\N$. It is a
closed subspace of the completely metrizable space $D^\N$, hence
a Baire space. Since $f_0$ is injective for every $f\in M$, we have $M\subseteq Z$.
The discrete topology on $D$ makes the inclusion of $M$ into $Z$
continuous, so $r\upharpoonright M$ is Borel.

Let $\Gamma=\{T_\pi:\pi\in\operatorname{Sym}(\N)\}\leq\operatorname{Homeo}(M)$,
where $T_\pi(a)=a\circ\pi^{-1}$.
We show that for any nonempty open sets $U,V\subseteq M$, there is a
$T\in\Gamma$ with $T(U)\cap V\ne\varnothing$. Choose finite injective
sequences $s,t$ in $D$ with
$U_s\subseteq U$ and $U_t\subseteq V$, where $U_s=\{a\in M:s\subseteq a\}$.
Extend $\ran(s)\cup\ran(t)$ to a countably infinite subset $C$ of $D$.
Choose $a\in U_s$ and $b\in U_t$ with $\ran(a)=\ran(b)=C$.
Since $a$ and $b$ are injective enumerations of $C$, there is a
permutation $\pi$ of $\N$ such that $b=a\circ\pi^{-1}$. Thus
$b=T_\pi(a)\in T_\pi(U)\cap V$.

For $n,k\in\N$, let $A_{n,k}=\{a\in M:r(a)(n)=k\}$.
Each $A_{n,k}$ is $\Gamma$-invariant. Indeed, $\ran(T_\pi(a))=\ran(a)$,
so $r(T_\pi(a))=r(a)$. Hence $a\in A_{n,k}$ if and only if
$T_\pi(a)\in A_{n,k}$.
Each $A_{n,k}$ has the Baire property since it is Borel. By the first topological
0-1 law \cite[Theorem~8.46]{Kechris}, $A_{n,k}$ is either meager
or comeager in $M$.

For each $n$, the family $\{A_{n,k}:k\in\N\}$ is a disjoint cover of the
nonempty Baire space $M$, so there is a unique $x(n)\in\N$ such that
$A_{n,x(n)}$ is comeager. Since $\bigcap_{n\in\N} A_{n,x(n)}$ is comeager,
it contains some $a$ in the nonempty basic open set $\{a\in M:a(0)=(x,z_x)\}$.
Then $r(a)=x=a_0(0)\in\ran(a_0)$, a contradiction.
\end{proof}

Suppose $\HH$ admits a Borel three-coloring. To obtain the choice
ruled out by \tref{Lemma}{lem:friedman}, we first restrict the coloring
to the vertices $(f,c)$ for a fixed $f\in Z$. Enumerating the
antichain $\mathcal A_{f_0(0)}$ identifies this subgraph with
$K_3^\N$, the graph on $3^\N$ in which two sequences are adjacent
exactly when they differ at every coordinate. The following lemma
shows how the restricted coloring singles out one coordinate and
hence a finite sequence in $\mathcal A_{f_0(0)}$.

\begin{lemma}\label{lem:coordinate-projection}
For $k\in\N$ and $i<3$, define $e_{k,i}=0^k{}^\frown i^\frown0^\omega$.
For every Borel three-coloring $\gamma$ of $K_3^\N$, there is a unique $n\in\N$
such that $\gamma(e_{n,0})$, $\gamma(e_{n,1})$, and $\gamma(e_{n,2})$ are pairwise distinct.
\end{lemma}
\begin{proof}
\numberclaimswithin{lemma}
The constant sequences $\bar0,\bar1,\bar2$ form a triangle, so we may relabel the colors to have
$\gamma(\bar i)=i$ for $i<3$.

\begin{claim}\label{clm:different-colors}
Some $a,b\in\{1,2\}^\N$ differ at exactly one coordinate $n$ and have
different colors.
\end{claim}
\begin{claimproof}{clm:different-colors}
For $i=1,2$, let $C_i=\{x\in\{1,2\}^\N:\gamma(x)=i\}$. Every point of
$\{1,2\}^\N$ is adjacent to $\bar0$, so these two Borel sets partition
$\{1,2\}^\N$.

Suppose the claim fails. Changing one coordinate of a sequence in
$\{1,2\}^\N$ preserves its color. Repeating it shows that each
$C_i$ is invariant under finite changes. By the second topological
0-1 law \cite[Theorem~8.47]{Kechris}, each $C_i$ is meager or
comeager. Since $\{1,2\}^\N$ is a nonempty Baire space, exactly one
of $C_1,C_2$ is comeager.
The homeomorphism of $\{1,2\}^\N$ that interchanges $1$ and $2$
at every coordinate sends each point to a neighbor. It therefore
exchanges $C_1$ and $C_2$, contradicting the fact that exactly one
of them is comeager.
\end{claimproof}

Fix $a,b,n$ as in \tref{Claim}{clm:different-colors}.

\begin{claim}\label{clm:test-colors}
$\gamma(e_{n,i})=i$ for each $i<3$.
\end{claim}
\begin{claimproof}{clm:test-colors}
Define $p\in3^\N$ by
\[
 p(k)=
 \begin{cases}
  0,      & k=n,\\
  3-a(k), & k\ne n.
 \end{cases}
\]
Since $\{\gamma(a),\gamma(b)\}=\{1,2\}$, any vertex
adjacent to both $a$ and $b$ must have color $0$. The vertex $p$ is adjacent to both, so
$\gamma(p)=0$. Also, $e_{n,1}$ is adjacent to both $p$ and $\bar2$, and
$e_{n,2}$ is adjacent to both $p$ and $\bar1$. Now $\gamma(\bar2)=2$
forces $\gamma(e_{n,1})=1$, and $\gamma(\bar1)=1$ forces $\gamma(e_{n,2})=2$.
Finally, $\gamma(e_{n,0})=\gamma(\bar0)=0$.
\end{claimproof}

For uniqueness, fix $k\ne n$ and let $j=3-a(k)\in\{1,2\}$.
Each of $e_{k,0}$ and $e_{k,j}$ is adjacent to both $a$ and $b$.
Hence $\gamma(e_{k,0})=\gamma(e_{k,j})=0$.
\end{proof}

We first show that the sequences selected for two enumerations of the
same range are compatible. For each $f\in Z$, we then take the union
of the sequences selected as each entry of $f$ is placed first in turn,
extending the union by zeros if it is finite. This gives a Borel choice
of a real $r(f)\notin\ran(f_0)$ depending only on $\ran(f)$, contrary
to \tref{Lemma}{lem:friedman}.

\begin{theorem}\label{th:single}
$\HH$ admits no Borel three-coloring.
\end{theorem}

\begin{proof}
\numberclaimswithin{lemma}
Suppose $\gamma$ is a Borel three-coloring of $\HH$. For each $f\in Z$,
identify each map $c\colon\mathcal A_{f_0(0)}\to3$ with its zero
extension to $\N^{<\N}$.
In particular, $(f,\bar i)$ denotes the vertex obtained from the
constant map with value $i$ on $\mathcal A_{f_0(0)}$.
Define $\gamma_f\colon 3^{\mathcal A_{f_0(0)}}\to3$ by
$\gamma_f(c)=\gamma(f,c)$.

\begin{claim}\label{clm:fiber-coloring}
For each $f\in Z$, $\gamma_f$ is a Borel three-coloring of
$K_3^{\mathcal A_{f_0(0)}}$.
\end{claim}
\begin{claimproof}{clm:fiber-coloring}
Fix $f\in Z$. Since $\gamma$ is Borel, so is $\gamma_f$.
Suppose $c$ and $c'$ are adjacent in
$K_3^{\mathcal A_{f_0(0)}}$. Since $\mathcal A_{f_0(0)}$ is an
antichain, any two compatible $w,w'\in\mathcal A_{f_0(0)}$ are equal.
The adjacency of $c$ and $c'$ then gives $c(w)\ne c'(w)=c'(w')$.
Thus $(f,c)$ and $(f,c')$ are adjacent in $\HH$, so
$\gamma_f(c)=\gamma(f,c)\ne\gamma(f,c')=\gamma_f(c')$.
\end{claimproof}

For $f\in Z$, $w\in\mathcal A_{f_0(0)}$, and $i<3$, define
$e^f_{w,i}\colon\mathcal A_{f_0(0)}\to3$ by
\[
 e^f_{w,i}(u)=
 \begin{cases}
  i, & u=w,\\
  0, & u\ne w.
 \end{cases}
\]
By \tref{Lemma}{lem:coordinate-projection} applied
to $\gamma_f$, there is a unique $w\in\mathcal A_{f_0(0)}$ for which
$\{\gamma_f(e^f_{w,i}):i<3\}$ has three elements.
Denote this $w$ by $\sigma(f)$. For $w\in\N^{<\N}$ and $f\in Z$,
\[
 w=\sigma(f)\quad\Longleftrightarrow\quad
 w\in\mathcal A_{f_0(0)}\ \text{ and }\
 \gamma_f(e^f_{w,i})\ne\gamma_f(e^f_{w,j})\quad\text{for all }i<j<3.
\]
For fixed $w$ and $i$, the map $f\mapsto e^f_{w,i}$ is Borel on
$\{f\in Z:w\in\mathcal A_{f_0(0)}\}$. Since $\gamma$ is Borel,
the displayed equivalence shows that $f\mapsto\sigma(f)$ is Borel.

\begin{claim}\label{clm:compatible-sequences}
If $g,g'\in Z$ and $\ran(g)=\ran(g')$,
then $\sigma(g)$ and $\sigma(g')$ are compatible.
\end{claim}
\begin{claimproof}{clm:compatible-sequences}
Fix $g,g'\in Z$ with the same range. Define
$c\colon\mathcal A_{g_0(0)}\to3$ and $c'\colon\mathcal A_{g'_0(0)}\to3$ by
\[
 c(w)=
 \begin{cases}
  0, & w=\sigma(g),\\
  1, & w\ne\sigma(g),
 \end{cases}
 \qquad
 c'(w')=
 \begin{cases}
  0, & w'=\sigma(g'),\\
  2, & w'\ne\sigma(g').
 \end{cases}
\]

We show that
\[
 (g,c)\sim_{\HH}(g',c')\quad\Longleftrightarrow\quad
 \sigma(g)\text{ and }\sigma(g')\text{ are incompatible}.
\]
We have $\ran(g)=\ran(g')$. By \tref{Definition}{def:graph}, the two
vertices are therefore adjacent exactly when $c(w)\ne c'(w')$ for every
compatible pair $w\in\mathcal A_{g_0(0)}$, $w'\in\mathcal A_{g'_0(0)}$.
For such $w,w'$, we have $c(w)=c'(w')$ exactly when
$w=\sigma(g)$ and $w'=\sigma(g')$. Thus the edge condition holds
exactly when $\sigma(g)$ and $\sigma(g')$ are incompatible.

We now show that $(g,c)$ and $(g',c')$ are not adjacent in $\HH$.
For $i=1,2$, the map $e^g_{\sigma(g),i}$ takes the value $i$ at
$\sigma(g)$ and $0$ elsewhere on $\mathcal A_{g_0(0)}$. Thus $c$ and
$e^g_{\sigma(g),i}$ differ at every coordinate and are adjacent in
$K_3^{\mathcal A_{g_0(0)}}$. By \tref{Claim}{clm:fiber-coloring},
$\gamma_g(c)\ne\gamma_g(e^g_{\sigma(g),i})$ for $i=1,2$.
By the choice of $\sigma(g)$, the three colors
$\gamma_g(e^g_{\sigma(g),i})$, $i=0,1,2$, are pairwise distinct.
Hence $\gamma(g,c)=\gamma_g(e^g_{\sigma(g),0})=\gamma(g,\bar0)$.
Similarly, $\gamma(g',c')=\gamma(g',\bar0)$.

The vertices $(g',\bar1)$ and $(g',\bar2)$ are adjacent in $\HH$, and
$(g',\bar0)$ is adjacent to both. Since $\ran(g)=\ran(g')$, $(g,\bar0)$
is also adjacent to both. Hence $(g',\bar0)$ and $(g,\bar0)$ must have
the remaining color, so $\gamma(g,\bar0)=\gamma(g',\bar0)$.
Thus $\gamma(g,c)=\gamma(g',c')$, so $(g,c)$ and $(g',c')$ are not adjacent.
It follows that $\sigma(g)$ and $\sigma(g')$ are compatible.
\end{claimproof}

For $j\in\N$, let $f^{(j)}$ be obtained from $f$ by interchanging
entries $0$ and $j$, and put $w_j(f)=\sigma(f^{(j)})$. All the
$f^{(j)}$ have the same range, so the $w_j(f)$ are pairwise compatible
by \tref{Claim}{clm:compatible-sequences}. Write
$u_f=\bigcup_{j\in\N}w_j(f)$ and define $r\colon Z\to\N^\N$ by
\[
  r(f)=
  \begin{cases}
    u_f,              & \text{if } u_f\in\N^\N,\\
    u_f{}^\frown 0^\omega, & \text{if } u_f\in\N^{<\N}.
  \end{cases}
\]

\begin{claim}\label{clm:range-choice}
$r\colon Z\to\N^\N$ is a Borel map such that
$r(f)\notin\ran(f_0)$ for every $f\in Z$ and
$r(f)=r(f')$ whenever $f,f'\in Z$ have the same range.
\end{claim}
\begin{claimproof}{clm:range-choice}
Since $\sigma$ is Borel, so is each map $f\mapsto w_j(f)=\sigma(f^{(j)})$.
Fix $k\in\N$. For $i>0$,
\[
 r(f)(k)=i
 \quad\Longleftrightarrow\quad
 (\exists j\in\N)\bigl(k<|w_j(f)|\ \text{and}\ w_j(f)(k)=i\bigr).
\]
Thus the sets $\{f\in Z:r(f)(k)=i\}$, $i>0$, are Borel.
Their union has complement $\{f\in Z:r(f)(k)=0\}$ in $Z$.
Hence $r$ is Borel.

Fix $f\in Z$. For every $j\in\N$, $r(f)$ extends
$w_j(f)\in\mathcal A_{f_0(j)}$, so $r(f)$ differs from $f_0(j)$
at coordinate $|w_j(f)|-1$. Thus $r(f)\notin\ran(f_0)$.

Suppose $f,f'\in Z$ have the same range. To see that
$\{w_j(f):j\in\N\}=\{w_k(f'):k\in\N\}$, take any $w_j(f)$ from the
left-hand side. Choose $k\in\N$ with $f'(k)=f(j)$. Then $w_j(f)$ and
$w_k(f')$ belong to the same antichain $\mathcal A_{f_0(j)}$.
By \tref{Claim}{clm:compatible-sequences} applied to $f^{(j)}$ and
$(f')^{(k)}$, they are compatible. Hence $w_j(f)=w_k(f')$ belongs to
the right-hand side. The reverse inclusion follows by symmetry.
Thus $r(f)=r(f')$.
\end{claimproof}

\tref{Claim}{clm:range-choice} contradicts \tref{Lemma}{lem:friedman}.
This completes the proof.
\end{proof}

\section{Coloring the categorical product}\label{sec:example-proof}

In this section we complete the proof of the \hyperref[th:example]{Main Theorem} by
giving a Borel three-coloring of the categorical product. We first give a sufficient
condition for the categorical product of $\HH$ with an arbitrary Borel graph to
admit such a coloring.

Fix a Borel relation $F\subseteq\N^\N\times[\N]^\N$ with nonempty
sections, and let $Z$ and $\HH$ be as in Section~\ref{sec:second-factor}.
For a Borel graph $\mathcal J$ on $X$,
let $\mathcal K$ be the graph on $X\times Z$ given by
\[
 (x,f)\sim_{\mathcal K}(x',f')\quad\Longleftrightarrow\quad
 x\sim_{\mathcal J}x'\ \text{ and }\ \ran(f)=\ran(f').
\]
A set $A\subseteq X\times Z$ is $\mathcal K$-invariant if $q'\in A$
whenever $q\in A$ and $q\sim_{\mathcal K}q'$. In this case
$A^c=(X\times Z)\setminus A$ is also $\mathcal K$-invariant.

\begin{samepage}
\begin{lemma}\label{lem:product-criterion}
Let $A\subseteq X\times Z$ be a $\mathcal K$-invariant Borel set.
Suppose that $\mathcal K\upharpoonright A$ admits a Borel three-coloring
$\alpha$ and that there is a Borel map $r\colon A^c\to\N^\N$ that is
constant on each edge of $\mathcal K\upharpoonright A^c$ and satisfies
$r(x,f)\notin\ran(f_0)$ for every $(x,f)\in A^c$.
Then $\mathcal J\times\HH$ admits a Borel three-coloring.
\end{lemma}
\end{samepage}

\begin{proof}
For $(f,c)\in V(\HH)$, define
$\bar c\colon\N^\N\setminus\{f_0(0)\}\to3$ by
\[
 \bar c(t)=i\quad\Longleftrightarrow\quad
 (\exists w\in\mathcal A_{f_0(0)})\bigl(t\in[w]\ \text{and}\ c(w)=i\bigr)
\]
for $i<3$.
It follows that the map $((f,c),t)\mapsto\bar c(t)$ is Borel.

Define $\gamma\colon X\times V(\HH)\to3$ by
\[
 \gamma(x,(f,c))=
 \begin{cases}
  \alpha(x,f),    & (x,f)\in A,\\
  \bar c(r(x,f)), & (x,f)\in A^c.
 \end{cases}
\]
On $A^c$, $r(x,f)\notin\ran(f_0)$, so $r(x,f)\ne f_0(0)$.
Thus $\gamma$ is a well-defined Borel map.

To see that $\gamma$ is a three-coloring, let $(x,(f,c))$ and
$(x',(f',c'))$ be adjacent in $\mathcal J\times\HH$. By the definition of the
categorical product, $x\sim_{\mathcal J} x'$ and $(f,c)\sim_\HH(f',c')$. The latter implies
$\ran(f)=\ran(f')$, so $(x,f)\sim_{\mathcal K}(x',f')$. By
$\mathcal K$-invariance, both
pairs lie in $A$ or both lie in $A^c$.

If both pairs lie in $A$, then $\alpha(x,f)\ne\alpha(x',f')$
because $\alpha$ colors $\mathcal K\upharpoonright A$.

If both pairs lie in $A^c$, let $t=r(x,f)=r(x',f')$. The unique initial segments
$w$ and $w'$ of $t$ in $\mathcal A_{f_0(0)}$ and $\mathcal A_{f'_0(0)}$,
respectively, are compatible. By \tref{Definition}{def:graph},
$\bar c(t)=c(w)\ne c'(w')=\bar c'(t)$. Thus $\gamma$ takes different
values at the two endpoints in both cases.
\end{proof}

We now apply \tref{Lemma}{lem:product-criterion} to the first factor
constructed in Section~\ref{sec:first-factor}.

\begin{proof}[Proof of the {\hyperref[th:example]{Main Theorem}}]
Take $B$ and $\beta$ from \tref{Proposition}{prop:tv} and let
$F=(\N^\N\times[\N]^\N)\setminus B$. By parts (i) and (ii) of that
proposition, each section of $F$ is nonempty and
$\cb(\G\upharpoonright B)=\aleph_0$. For this $F$, let $\HH$ be the graph of
\tref{Definition}{def:graph}. By \tref{Theorem}{th:single}, $\cb(\HH)\ge4$.

In the notation of \tref{Lemma}{lem:product-criterion}, take $X=B$
and $\mathcal J=\G\upharpoonright B$. Let
\[
 A=\{((t,y),f)\in B\times Z:t\in\ran(f_0)\}.
\]
The set $A$ is $\mathcal K$-invariant. Indeed, if
$((t,y),f)\sim_{\mathcal K}((t',y'),f')$, then $t=t'$ and
$\ran(f)=\ran(f')$, so $t\in\ran(f_0)$ if and only if
$t'\in\ran(f'_0)$. Also, $A$ is Borel since $t\in\ran(f_0)$ exactly
when $f_0(i)=t$ for some $i\in\N$.

For $((t,y),f)\in A$, let $i$ be the unique index with $f_0(i)=t$
and put $z=f_1(i)$. Since $(t,z)=f(i)\in F=B^c$, we have
$z\notin B_t$. Define
\[
  \alpha((t,y),f)=\beta((t,y),z).
\]
On each Borel set where $f_0(i)=t$, the map $\alpha$ is given by
$((t,y),f)\mapsto\beta((t,y),f_1(i))$. Hence $\alpha$ is Borel.

To see that $\alpha$ is a three-coloring of $\mathcal K\upharpoonright A$,
let $((t,y),f)$ and $((t,y'),f')$ be adjacent in this graph. Since
$\ran(f)=\ran(f')$, the same pair $(t,z)$ is used at both endpoints.
Since $y$ and $y'$ are adjacent in $\Sh\upharpoonright B_t$,
part (iii) of \tref{Proposition}{prop:tv} gives
\[
  \alpha((t,y),f)=\beta((t,y),z)\ne\beta((t,y'),z)=\alpha((t,y'),f').
\]

Define
\[
 r\colon A^c\to\N^\N,\qquad r((t,y),f)=t.
\]
This map is Borel
and $t\notin\ran(f_0)$ by the definition of $A$. Since adjacent
vertices have the same first coordinate $t$, $r$ is constant on each
edge of $\mathcal K\upharpoonright A^c$.

By \tref{Lemma}{lem:product-criterion}, $(\G\upharpoonright B)\times\HH$
admits a Borel three-coloring. Both factors have Borel chromatic number
at least three. By \cite[Proposition~4.25]{KM}, so does their categorical product.
Hence $\cb((\G\upharpoonright B)\times\HH)=3$.
\end{proof}

\begin{proof}[Proof of the {\hyperref[cor:four]{Corollary}}]
For each positive integer $n$, let $K_n$ be the complete graph on
$\{0,\ldots,n-1\}$.
For any Borel graph $\mathcal L$,
\[
  \cb(K_n\times\mathcal L)=\min\{n,\cb(\mathcal L)\}.
\]
The coordinate projections give the upper bound. For the lower bound,
let $c$ be a Borel $k$-coloring of $K_n\times\mathcal L$ with $k<n$.
As in the proof of \cite[Theorem~6.6.2]{GR}, define
\[
  d(x)=\min\bigl\{a<k:\lvert\{i<n:c(i,x)=a\}\rvert\ge2\bigr\}.
\]
This gives a Borel $k$-coloring of $\mathcal L$, since a color occurring
twice over $x$ cannot occur over any neighbor of $x$.

Let $\mathcal J=\G\upharpoonright B$ and $\HH$ be the factors constructed
in the proof of the \hyperref[th:example]{Main Theorem}. Set
$\HH_*=K_4\times\HH$, $\G_{\aleph_0}=\mathcal J$, and
$\G_m=K_m\times\mathcal J$ for $4\le m<\aleph_0$. The formula above
gives $\cb(\HH_*)=4$ and $\cb(\G_m)=m$ for finite $m$, while
$\cb(\mathcal J)=\aleph_0$ by \tref{Proposition}{prop:tv}(ii).
The shift graph is locally finite since each $y$ has one successor and only
finitely many predecessors. It is acyclic, since a vertex $y$ with least
$\min y$ on a cycle would have two neighbors with larger minima, but
only its successor has a larger minimum. Thus $\mathcal J$ is locally
finite and bipartite, and so is $K_m\times\mathcal J$ for each finite $m$.

For every $m$, the projections onto $\mathcal J$ and $\HH$ give a Borel
homomorphism from $\G_m\times\HH_*$ to $\mathcal J\times\HH$, whose
Borel chromatic number is three. Since both $\G_m$ and $\HH_*$ have
Borel chromatic number at least three, \cite[Proposition~4.25]{KM}
gives the reverse inequality.
\end{proof}

The \hyperref[th:example]{Main Theorem} suggests the following question.

\begin{question}\label{qu:triples}
For which cardinals $3\le m<n\le\aleph_0$ are there Borel graphs
$\G$ and $\HH$ such that
\[
 \bigl(\cb(\G),\cb(\HH),\cb(\G\times\HH)\bigr)=(\aleph_0,n,m)\,?
\]
\end{question}

\section*{AI methodology}
The central mathematical ideas are due to the author. The author developed
the technical arguments with the assistance of OpenAI's ChatGPT. The author
also used ChatGPT to locate relevant references and to proofread the manuscript.
The author takes full responsibility for the content of the paper and
the accuracy of its references.


\begin{thebibliography}{99}
\bibitem{CMSV}
R. Carroy, B. D. Miller, D. Schrittesser, and Z. Vidny\'anszky,
Minimal definable graphs of definable chromatic number at least three,
\textit{Forum Math. Sigma} \textbf{9} (2021), e7, 1--16.
\bibitem{ES}
M. El-Zahar and N. W. Sauer, The chromatic number of the product of two
4-chromatic graphs is 4, \textit{Combinatorica} \textbf{5} (1985), 121--126.
\bibitem{Friedman}
H. Friedman, On the necessary use of abstract set theory,
\textit{Adv. Math.} \textbf{41} (1981), 209--280.
\bibitem{GR}
C. Godsil and G. Royle, \textit{Algebraic Graph Theory},
Graduate Texts in Mathematics, vol.~207, Springer-Verlag, New York, 2001.
\bibitem{Hajnal}
A. Hajnal, The chromatic number of the product of two $\aleph_1$-chromatic
graphs can be countable, \textit{Combinatorica} \textbf{5} (1985), 137--139.
\bibitem{Hedetniemi}
S. T. Hedetniemi, \textit{Homomorphisms of graphs and automata},
Ph.D. thesis, University of Michigan, 1966.
\bibitem{Kechris}
A. S. Kechris, \textit{Classical Descriptive Set Theory},
Graduate Texts in Mathematics, vol.~156, Springer-Verlag, New York, 1995.
\bibitem{KM}
A. S. Kechris and A. S. Marks, \textit{Descriptive Graph Combinatorics},
preliminary version, October 9, 2020.
\bibitem{KST}
A. S. Kechris, S. Solecki, and S. Todor\v cevi\'c, Borel chromatic
numbers, \textit{Adv. Math.} \textbf{141} (1999), 1--44.
\bibitem{Rinot}
A. Rinot, Hedetniemi's conjecture for uncountable graphs,
\textit{J. Eur. Math. Soc.} \textbf{19} (2017), 285--298.
\bibitem{Shitov}
Y. Shitov, Counterexamples to Hedetniemi's conjecture,
\textit{Ann. of Math.} (2) \textbf{190} (2019), 663--667.
\bibitem{Tardif}
C. Tardif, The chromatic number of the product of 5-chromatic graphs can
be 4, \textit{Combinatorica} \textbf{43} (2023), 1067--1073.
\bibitem{TV}
S. Todor\v cevi\'c and Z. Vidny\'anszky, A complexity problem for
Borel graphs, \textit{Invent. Math.} \textbf{226} (2021), 225--249.
\bibitem{Zhu}
X. Zhu, A survey on Hedetniemi's conjecture,
\textit{Taiwanese J. Math.} \textbf{2} (1998), 1--24.
\end{thebibliography}
\end{document}